\documentclass[11pt,a4paper]{amsart}
\usepackage{amsmath}
\usepackage{amssymb}
\usepackage{amsfonts}
\usepackage{amsthm}
\usepackage[margin=1in]{geometry}
\usepackage[english]{babel}
\usepackage{setspace}
\usepackage{url}
\newtheorem{theorem}{Theorem}
\newtheorem{corollary}[theorem]{Corollary}

\newtheorem{lemma}{Lemma}[section]

\newtheorem{othertheorem}{Theorem}

\title[Local $L^2$-mass and sign changes along vertical segments]
      {Local $L^2$-mass and sign changes of Hecke--Maass cusp forms along vertical segments}
\author{Doyeob Lee}
\address{50 Yonsei-ro, Seodaemun-gu, Seoul 03722, Republic of Korea}
\email{doyeob@yonsei.ac.kr}

\date{}

\begin{document}

\begin{abstract}
Let $\phi$ be an \(L^2\)-normalized even Hecke--Maass cusp form for $SL_2(\mathbb{Z})$ with
Laplace eigenvalue $\frac14+t_\phi^2$. Fix \(0< \varepsilon<1/2\) and $1<a<b$. We show that the $L^2$-mass of $\phi$ on any rectangle of width at least $t_\phi^{-1+\varepsilon}$ with vertical side $[a,b]$ is bounded below by a constant multiple of its area,
uniformly in the horizontal position. 
As an application, we refine a recent result of Ki on sign changes of $\phi$ along
vertical segments by allowing the vertical interval to be prescribed in advance.
\end{abstract}
\maketitle
\section{Introduction} We let $\Gamma = SL_2(\mathbb{Z})$ be the full modular group. 
We write $\mathbb{X} = \Gamma \backslash \mathbb{H}$ for the modular surface.
The even Maass cusp forms are functions $\phi : \mathbb{H} \to \mathbb{R}$ satisfying

\begin{enumerate}
\setlength{\itemsep}{1em}
    \item[(i)] $\Delta \phi + \lambda \phi = 0, \qquad \lambda = \lambda_\phi > 0,$
    \item[(ii)] $\phi(\gamma z) = \phi(z), \qquad \gamma \in \Gamma,$
    \item[(iii)] $\phi(\sigma z) = \phi(z), \qquad \sigma(z) = -\overline{z},$
    \item[(iv)] $\phi \in L^2(\mathbb{X})$ such that
    $\int_{\mathbb{X}} \phi^2(z) \frac{dxdy}{y^2} = 1.$
\end{enumerate}

Also, we assume that $\phi$ is an eigenfunction of all the Hecke operators $T_n$, $n \geq 1$
\[
T_n f(z) = \frac{1}{\sqrt{n}} 
\sum_{ad=n} \sum_{b \bmod d} f\left(\frac{az+b}{d}\right).
\]
For the eigenvalue $\lambda_\phi$, we write $\lambda_\phi = \frac{1}{4}+t_\phi^2$. The study of sign changes of Maass forms along curves on the modular surface is closely related to the problem of counting their nodal domains.

Recently, Ki [Ki26] established the optimal \(L^4\)-norm bound for Hecke–Maass cusp forms, confirming the Iwaniec–Sarnak conjecture \cite{IwaniecSarnak1995} for \(p=4\). As an application, he obtained lower bounds for the number of sign changes along horizontal and vertical segments.

For \(0<\varepsilon<1/2\), define the short horizontal intervals
\[
h_k=\left[
-\frac12+\frac{k-1}{t_\phi^{1-\varepsilon}},
-\frac12+\frac{k}{t_\phi^{1-\varepsilon}}
\right),
\qquad
1\leq k<t_\phi^{1-\varepsilon}.
\]

Ki \cite[Theorem 1.4(2)]{Ki_2026} proved the following result.
\begin{othertheorem}[Ki, 2026]
    Let \(\varepsilon >0\) and \(0 < \varepsilon_1 < \varepsilon / 10^{7}.\) Then, there exist constants \(a >0\) and \(h >0\) such that there exists \(X_k \in h_k\) for each \(1 \le k < t_{\phi}^{1-\varepsilon},\) except for at most \(\left[t_{\phi}^{1-\varepsilon - \varepsilon_1/10} \right]\) many \(h_k\)'s, such that \[K^{\beta_k}(\phi) \gg _{\varepsilon_1} t_{\phi}^{1-\varepsilon_1}\] for \(\beta_{k} = \{X_k + iy: a \le y < a+h\}.\)
\end{othertheorem} Here \(K^\beta(\phi)\) denotes the number of sign changes of \(\phi\) along the segment \(\beta\). The important feature of Ki's theorem is that it guarantees the existence of a vertical segment with sufficiently many sign changes in almost every short horizontal interval \(h_k\). However, the vertical interval \([a,a+h]\) cannot be prescribed in advance in his argument. This restriction arises from the estimation of the off-diagonal terms in the local \(L^2\)-mass, following the method of Ghosh, Reznikov, and Sarnak [GRS13].

In this paper, we remove this restriction by
establishing a uniform lower bound for the local
$L^2$-mass on rectangles with an arbitrary fixed
vertical interval.

Our main observation is that, after restricting
the Fourier expansion to a suitable range
$n\asymp t_\phi$, the $L^2$-mass along vertical
segments admits an asymptotic formula uniformly
in the horizontal position (Lemma 2.3).
For the off-diagonal terms, we use quantum unique
ergodicity for fixed shifts and the rapid decay
of the integrals of products of two $K$-Bessel
functions for large shifts.

\begin{theorem}\label{thm:main}
    Let $0<\varepsilon<1/2$ and fix $1<a<b$.
    Then, for any interval
    $I\subset\mathbb{R}/\mathbb{Z}$ with
    $|I|\geq t_\phi^{-1+\varepsilon}$, we have
    \[
        \int_I\int_a^b|\phi(x+iy)|^2\,dy\,dx
        \gg_{a,b}|I|,
    \]
    as $t_\phi\to\infty$, uniformly in $I$.
    The implied constant depends only on $a$ and $b$,
    while the threshold for $t_\phi$ may also
    depend on $\varepsilon$.
\end{theorem}

Combining Theorem~\ref{thm:main} with Ki's argument,
we obtain the following corollary.
\begin{corollary}\label{cor}
    Let \(0<\varepsilon <1/2\) and \(0 < \varepsilon_1 < \varepsilon / 10^{7}.\) Then, for fixed \(1<a<b\), there exists \(X_k \in h_k\) for each \(1 \le k < t_{\phi}^{1-\varepsilon},\) except for at most \(\left[t_{\phi}^{1-\varepsilon - \varepsilon_1/10} \right]\) many \(h_k\)'s, such that \[K^{\beta_k}(\phi) \gg _{\varepsilon_1,a,b} t_{\phi}^{1-\varepsilon_1}\] for \(\beta_{k} = \{X_k + iy: a \le y < b\}.\)
\end{corollary}

\subsection*{Use of AI tools} Discussions with ChatGPT (OpenAI) led to the observation that quantum unique ergodicity \cite{Lindenstrauss2006, Soundararajan2010} in the form of Lemma 2.2 can be applied in the proof of Lemma 2.3. Generative AI tools were also used throughout the preparation of this paper to check the computations. They also assisted with the exposition and editing of the manuscript. The author takes full responsibility for the mathematical content.

\section{Preliminaries}
We recall \[\phi(z) = \sum_{n \neq 0} \rho_\phi(n) \sqrt{y}K_{it_{\phi}}(2\pi |n|y) e(nx),\] where \(K_\nu(y)\) is the $K$-Bessel function, \(\rho_\phi(n)=\rho_\phi(1)\lambda_\phi(|n|)\) with \(\rho_\phi(1)\in\mathbb R\), and \(\lambda_\phi(n)\in\mathbb R\) are the Hecke eigenvalues.
Put \[c_{\phi,n}(y) = \rho _{\phi}(n)\sqrt{y}  K_{it_{\phi}}(2\pi|n|y),\] and $c_{\phi,0}(y)=0$.

Throughout the rest of the paper we fix \(1<a<b\) and \(0<c_1<c_2<\frac{1}{2\pi b}\), a real-valued \(\chi\in C_c^\infty((c_1,c_2))\) with \(0\le\chi\le1\) and \(\chi\not\equiv0\), and \(w\in C_c^\infty((a,b))\) with \(0\le w\le 1\) and \(w\not\equiv0\). Since \(c_1,c_2,\chi,w\) are chosen in terms of \(a\) and \(b\) only, we do not indicate the dependence of implied constants on them.

\begin{lemma}\label{lem:Bessel}
   For \(m,n\in[c_1t_\phi,c_2t_\phi)\), put
\[
I_{m,n}:=|\rho_\phi(1)|^2
\int_a^b yw(y)
K_{it_\phi}(2\pi my)K_{it_\phi}(2\pi ny)\,dy.
\]
Then, for any \(A>0\), we have
\[
I_{m,n}\ll_A
\frac{|\rho_\phi(1)|^2e^{-\pi t_\phi}}
{t_\phi(1+|m-n|)^A},
\]
where the implied constant depends only on \(A,a,b,c_1,c_2\) and \(w\).
\end{lemma}

\begin{proof}
    Put
\[
H(u)=\operatorname{arccosh}(1/u)-\sqrt{1-u^2},
\qquad
\Phi_n(y)=t_\phi H\left(\frac{2\pi ny}{t_\phi}\right).
\]
Since \(2\pi ny/t_\phi\) lies in a fixed compact subinterval of \((0,1)\), the uniform asymptotic expansion of \(K_{it}(t\xi)\) in terms of Airy functions due to Balogh \cite{Balogh1967} (see also \cite[Chap.~11, Ex.~10.6]{Olver1997} and \cite[Theorem~4.1]{Dunster2026}), combined with the asymptotic expansions of \(\operatorname{Ai}(-x)\) and \(\operatorname{Ai}'(-x)\) as \(x\to\infty\) \cite[\S9.7(ii)]{DLMF}, gives, for any integer \(N\ge1\),
\[
e^{\pi t_\phi/2}K_{it_\phi}(2\pi ny)
=
\frac{1}{\sqrt{t_\phi}}
\sum_{\pm}a_{\pm,n}(y)e^{\pm i\Phi_n(y)}
+O_N(t_\phi^{-N-1/2}),
\]
where
\[
a_{\pm,n}^{(j)}(y)\ll_{N,j}1
\]
for every nonnegative integer \(j\).

Thus, it suffices to estimate integrals of the form
\[
J_{m,n}^{\pm}:=\frac{1}{t_\phi}
\int_a^b g_{m,n}(y)
e^{i(\Phi_m(y)\pm\Phi_n(y))}\,dy,
\]
where \(g_{m,n}\in C_c^\infty((a,b))\) and \(g_{m,n}^{(j)}(y)\ll_j1\).

Note that
\[
\Phi_n'(y)
=-\frac{\sqrt{t_\phi^2-(2\pi ny)^2}}{y}.
\]
Hence, for \(m\neq n\),
\[
\begin{aligned}
|\Phi_m'(y)-\Phi_n'(y)|
&=\frac{4\pi^2y|m^2-n^2|}
{\sqrt{t_\phi^2-(2\pi my)^2}
+\sqrt{t_\phi^2-(2\pi ny)^2}}\\
&\asymp |m-n|.
\end{aligned}
\]
Moreover, by the mean value theorem,
\[
\left|
\frac{d^j}{dy^j}(\Phi_m(y)-\Phi_n(y))
\right|\ll_j |m-n|
\]
for every \(j\geq1\). Therefore, integrating by parts repeatedly, we obtain
\[
\begin{aligned}
J_{m,n}^{-}
&=-\frac{1}{it_\phi}
\int_a^b
\frac{d}{dy}
\left(
\frac{g_{m,n}(y)}
{\Phi_m'(y)-\Phi_n'(y)}
\right)
e^{i(\Phi_m(y)-\Phi_n(y))}\,dy\\
&\ll_N\frac{1}{t_\phi|m-n|^N}.
\end{aligned}
\]
Similarly, since
\[
|\Phi_m'(y)+\Phi_n'(y)|\asymp t_\phi,
\]
repeated integration by parts gives
\[
J_{m,n}^{+}\ll_N t_\phi^{-N-1}.
\]
For \(m=n\), the trivial bound \(J_{n,n}^{-}\ll t_\phi^{-1}\) suffices.

Collecting these estimates and taking \(N\geq A\), we obtain
\[
I_{m,n}\ll_A
\frac{|\rho_\phi(1)|^2e^{-\pi t_\phi}}
{t_\phi(1+|m-n|)^A},
\]
as desired.
\end{proof}

The following lemma is \cite[(A.2)]{zenz2026}.
\begin{lemma}\label{lem:QUE}
    For every \(A \in C_{c}^{\infty} ((a,b) \times \mathbb{R})\) and each fixed \(h\in\mathbb Z\), we have \begin{equation*}
        \int_{a}^{b} \sum_{n}A(y,n/t_{\phi}) c_{\phi,n}(y)\overline{c_{\phi,n-h}(y)} \frac{dy}{y^2} \\=\frac{3}{2\pi^2} \mathbf{1}_{h=0}\int_{a}^{b}\frac{dy}{y^2}\int_{0}^{2\pi} A\left(y,\frac{\cos \theta}{2\pi y}\right)\,d\theta +o(1),
    \end{equation*} as \(t_{\phi} \to \infty\).
\end{lemma}
In \cite[(A.2)]{zenz2026}, this is stated with
$c_{\phi,n}\overline{c_{\phi,n+h}}$ and the
constant $\frac{3}{\pi}\cdot\frac{1}{2\pi}$. Since \(c_{\phi,n}\) is real, replacing \(h\) by \(-h\) gives the form above.

The hypotheses of \cite{zenz2026} on the interval
$J=(a,b)$ are satisfied.
Indeed, $\overline{J}$ is a compact subset of
$(0,\infty)$, and for
$\gamma=\left(\begin{smallmatrix}
* & *\\ c & d
\end{smallmatrix}\right)\in\Gamma$, we have
\[
    \operatorname{Im}(\gamma i)
    =\frac{1}{c^2+d^2}\leq1,
    \qquad
    \operatorname{Im}(\gamma\varrho)
    =\frac{\sqrt{3}/2}{c^2-cd+d^2}
    \leq\frac{\sqrt{3}}{2},
    \qquad \varrho=e^{2\pi i/3}.
\]
Thus every lift of an elliptic point has height
at most $1$, and since $a>1$, the cylinder
$(\mathbb{R}/\mathbb{Z})\times[a,b]$
contains none of them.

\begin{lemma}\label{lem:uniform} We have
    \[\int_{a}^{b} w(y)\left|\sum_{n=1}^{\infty} \chi(n/t_{\phi})c_{\phi,n}(y) e(nx)\right|^2  dy =c+o(1)\] as \(t_{\phi} \to \infty\) uniformly for \(x\in[-1/2,1/2]\), where \[c =\frac3{2\pi^2}\int_a^bw(y)\int_0^{2\pi}\left|\chi\left(\frac{\cos\theta}{2\pi y}\right)\right|^2d\theta\,dy> 0.\]
\end{lemma}
\begin{proof}
The positivity of $c$ follows from the fact that,
for every $y\in[a,b]$,
\[
    \frac{1}{2\pi y}
    \geq\frac{1}{2\pi b}>c_2.
\]
Thus the range of $\cos\theta/(2\pi y)$
contains $(c_1,c_2)$.
Since $w$ and $\chi$ are nonnegative and
not identically zero, we have $c>0$.

Now,
    \begin{align*}
        &\int_{a}^{b} w(y)\left|\sum_{n=1}^{\infty} \chi(n/t_{\phi})\sqrt{y}\rho_{\phi}(n) K_{it_{\phi}}(2\pi n y) e(nx)\right|^2  dy \\&\qquad= \sum_{m,n} \chi(n/t_{\phi})\chi(m/t_{\phi})  \lambda_{\phi}(n)\lambda_{\phi}(m)e((n-m)x) I_{m,n}\\
        &\qquad= \sum_{|m-n| \le H} \chi(n/t_{\phi})\chi(m/t_{\phi}) \lambda_{\phi}(n)\lambda_{\phi}(m)e((n-m)x) I_{m,n} \\&\qquad\qquad+ \sum_{|m-n| >H} \chi(n/t_{\phi})\chi(m/t_{\phi}) \lambda_{\phi}(n)\lambda_{\phi}(m)e((n-m)x) I_{m,n}\\
        &\qquad= S_1 + S_2,
    \end{align*} say.
By Lemma \ref{lem:Bessel}, for \(S_2\), \begin{align*}
|S_2|
&\ll\frac{|\rho_\phi(1)|^2e^{-\pi t_\phi}}{t_\phi}
\sum_{|h|>H}\frac1{h^2}
\sum_{\substack{c_1t_\phi\le n,n+h<c_2t_\phi}}
|\lambda_\phi(n)\lambda_\phi(n+h)|\\
&\ll\frac{|\rho_\phi(1)|^2e^{-\pi t_\phi}}{Ht_\phi}
\sum_{c_1t_\phi\le n<c_2t_\phi}|\lambda_\phi(n)|^2\\
&\ll\frac{e^{-\pi t_\phi}}{Ht_\phi}
\sum_{c_1t_\phi\le n<c_2t_\phi}|\rho_\phi(n)|^2\\
&\ll\frac1H.
    \end{align*}
    Here the last inequality follows from
\cite[(15) and Proposition 3.7]{Ghosh2013} with
$\omega=c_2$, since
\[
    e^{-\pi t_\phi}
    \sum_{c_1t_\phi\leq n<c_2t_\phi}
    |\rho_\phi(n)|^2
    \leq
    \sum_{|n|\leq c_2t_\phi}
    |\widetilde{\rho}_\phi(n)|^2
    \ll t_\phi,
\]
where
$\widetilde{\rho}_\phi(n)
=e^{-\pi t_\phi/2}\rho_\phi(n)$.
    
For \(S_1\), 
\[S_1=\sum_{|h|\leq H}e(hx)
\int_a^b w(y) \sum_{n} \chi\left(\frac{n}{t_{\phi}}\right)\overline{\chi\left(\frac{n-h}{t_{\phi}}\right)} c_{\phi,n}(y) \overline{c_{\phi,n-h}(y)}\,dy.\] Note that
\[
\chi\left(\frac{n-h}{t_\phi}\right)
=\chi\left(\frac n{t_\phi}\right)
+O_\chi\left(\frac{|h|}{t_\phi}\right).
\]
By Cauchy–Schwarz and Parseval,
\[
\begin{aligned}
&\int_a^b|w(y)|\sum_n
|c_{\phi,n}(y)c_{\phi,n-h}(y)|dy\\
&\le\int_a^b|w(y)|
\left(\sum_n|c_{\phi,n}(y)|^2\right)^{1/2}
\left(\sum_n|c_{\phi,n-h}(y)|^2\right)^{1/2}dy\\
&=\int_a^b|w(y)|\int_{-1/2}^{1/2}
|\phi(u+iy)|^2du\,dy\\
&\ll 1.
\end{aligned}
\] Here the last inequality follows from $0 \leq w \leq 1$
and the $L^2$-normalization of $\phi$, since $a>1$
and hence
\[
    \int_a^b \int_{-1/2}^{1/2}
    |\phi(u+iy)|^2 \,du\,dy
    \leq b^2 \int_X |\phi(z)|^2
    \frac{dx\,dy}{y^2}
    = b^2.
\]
Thus, applying Lemma \ref{lem:QUE} with \(A(y,t)=y^2w(y)|\chi(t)|^2\), we obtain
\begin{align*}
&\int_a^b w(y)\sum_n
\chi\left(\frac n{t_\phi}\right)
\overline{\chi\left(\frac{n-h}{t_\phi}\right)}
c_{\phi,n}(y)\overline{c_{\phi,n-h}(y)}dy\\
&=\int_a^b\sum_n
y^2w(y)\left|\chi\left(\frac n{t_\phi}\right)\right|^2
c_{\phi,n}(y)\overline{c_{\phi,n-h}(y)}
\frac{dy}{y^2}
+O\left(\frac{|h|}{t_\phi}\right)\\
&=\frac3{2\pi^2}\mathbf1_{h=0}
\int_a^bw(y)\int_0^{2\pi}
\left|\chi\left(\frac{\cos\theta}{2\pi y}\right)\right|^2
d\theta\,dy\\
&\qquad+o_h(1)+O\left(\frac{|h|}{t_\phi}\right)\\
&=c\mathbf1_{h=0}+o_h(1)
+O\left(\frac{|h|}{t_\phi}\right).
\end{align*}
Therefore, \[
S_1=c+o_H(1)+O\left(\frac{H^2}{t_\phi}\right).
\]
Combining the estimates for \(S_1\) and \(S_2\), we obtain \[\int_a^bw(y)
\left|\sum_{n}\chi(n/t_\phi)
c_{\phi,n}(y)e(nx)\right|^2dy\\
=c
+O\left(\frac1H\right)
+o_H(1)+O\left(\frac{H^2}{t_\phi}\right)
\]
uniformly in \(x\).
Letting \(t_\phi\to\infty\) first and then \(H\to\infty\) completes the proof.
\end{proof}

\section{Proof of Theorem~\ref{thm:main}}

Put $\mathbb{T}=\mathbb{R}/\mathbb{Z}$ and let
\[
    p_\phi(x)=\sum_n\chi(n/t_\phi)e(nx),
    \qquad
    \phi_\chi(x,y)=\sum_n
    \chi(n/t_\phi)c_{\phi,n}(y)e(nx).
\]
Since
\[
    c_{\phi,n}(y)=
    \int_{\mathbb{T}}\phi(u+iy)e(-nu)\,du
\]
and $\chi(n/t_\phi)=0$ for $n\leq0$, we have
\[
    \phi_\chi(x,y)=
    \int_{\mathbb{T}}p_\phi(x-u)\phi(u+iy)\,du.
\]

Let
\[
    \widehat{\chi}(\xi)=
    \int_{\mathbb{R}}\chi(s)e(-s\xi)\,ds.
\]
Poisson summation applied to
$s\mapsto\chi(s/t_\phi)e(sx)$ gives
\[
    p_\phi(x)=t_\phi\sum_{m\in\mathbb{Z}}
    \widehat{\chi}(t_\phi(m-x)).
\]
Note that for $B>1$,
\[
    |p_\phi(x)|\ll_B
    t_\phi(1+t_\phi\|x\|)^{-B},
\]
where $\|x\|$ denotes the distance from $x$
to the nearest integer.

Let $I\subset\mathbb{T}$ be an interval with
$|I|\geq t_\phi^{-1+\varepsilon}$ and let $I'$
be the middle half of $I$.
Then,
\begin{align*}
    T_I&:=
    \int_{|I|/4\leq |v|\leq1/2}
    |p_\phi(v)|\,dv\\
    &\ll_B\int_{|I|/4}^\infty
    t_\phi(t_\phi v)^{-B}\,dv\\
    &\ll_B(t_\phi|I|)^{1-B}
    \leq t_\phi^{-\varepsilon(B-1)}.
\end{align*}

By Lemma 2.3, we have
\begin{align*}
    \int_{I'}\int_a^b
    |\phi_\chi(x,y)|^2\,dy\,dx
    &\geq\int_{I'}\int_a^b
    w(y)|\phi_\chi(x,y)|^2\,dy\,dx\\
    &=\left(\frac{c}{2}+o(1)\right)|I|,
\end{align*}
uniformly in $I$.
Hence, for $t_\phi$ sufficiently large,
\begin{equation}\label{eq:localized_mass}
    \int_{I'}\int_a^b
    |\phi_\chi(x,y)|^2\,dy\,dx
    \geq\frac{c}{4}|I|.
\end{equation}

Put $I^c=\mathbb{T}\setminus I$
and decompose $\phi_\chi$ as follows:
\[
    \phi_\chi(x,y)
    =\left(\int_I+\int_{I^c}\right)
    p_\phi(x-u)\phi(u+iy)\,du
    =M(x,y)+E(x,y),
\]
say.

If $x\in I'$ and $u\in I^c$, then
$\|x-u\|\geq |I|/4$.
Thus, by the Cauchy--Schwarz inequality,
\[
    |E(x,y)|^2
    \leq T_I\int_{I^c}
    |p_\phi(x-u)||\phi(u+iy)|^2\,du.
\]
For $u\in I^c$, we likewise have
\[
    \int_{I'}|p_\phi(x-u)|\,dx\leq T_I.
\]
Hence,
\begin{align*}
    \int_{I'}\int_a^b|E(x,y)|^2\,dy\,dx
    &\leq T_I^2\int_a^b\int_{I^c}
    |\phi(u+iy)|^2\,du\,dy\\
    &\ll_{a,b,B}t_\phi^{-2\varepsilon(B-1)}.
\end{align*}

For $M(x,y)$, by Parseval and the fact
that $0\leq\chi\leq1$, we obtain
\begin{align*}
    \int_{I'}|M(x,y)|^2\,dx
    &\leq\int_{\mathbb{T}}|M(x,y)|^2\,dx\\
    &=\sum_{n\in\mathbb{Z}}
    |\chi(n/t_\phi)|^2
    \left|\int_I\phi(u+iy)e(-nu)\,du\right|^2\\
    &\leq\int_I|\phi(u+iy)|^2\,du,
\end{align*}
where the last inequality follows by applying
Parseval to $\mathbf{1}_I(u)\phi(u+iy)$.

Therefore, by \eqref{eq:localized_mass},
\begin{align*}
    \frac{c}{4}|I|
    &\leq\int_{I'}\int_a^b
    |\phi_\chi(x,y)|^2\,dy\,dx\\
    &\leq2\int_I\int_a^b
    |\phi(x+iy)|^2\,dy\,dx
    +O_{a,b,B}(t_\phi^{-2\varepsilon(B-1)}).
\end{align*}

Choosing $B$ with $\varepsilon(B-1)\geq1$,
we obtain
\[
    \int_I\int_a^b|\phi(x+iy)|^2\,dy\,dx
    \gg_{a,b}|I|,
\]
as desired. \qed

\section{Proof of Corollary~\ref{cor}}

For completeness, we reproduce Ki's proof of
\cite[Theorem 1.4(2)]{Ki_2026}, adapted to our setting.
The argument is due to Ki. The main change
concerns the choice of the points $X_k$
\cite[Lemma 4.3(2)]{Ki_2026}: there, the lower bound for
the local $L^2$-mass, which in \cite{Ki_2026} is obtained
by the method of \cite{Ghosh2013} at the cost of taking
$a$ and $h$ large, is replaced by Theorem~\ref{thm:main}. We also replace $F(x)^2$ by $F(x)^2/(1+F(x))$ in the definition of $\mathcal{T}_M$.
This gives $J(X_k)\le t_\phi^{\varepsilon_1}F(X_k)$ directly, so that no pointwise
upper bound for $F(X_k)$ is needed.

Throughout this section, let
\[
    0<\varepsilon<1/2,\qquad
    0<\varepsilon_1<\varepsilon/10^7,\qquad
    0<\varepsilon_2<\varepsilon_1/10^7.
\]
We take
\[
    \delta=5\varepsilon_1,\qquad
    0<\varepsilon_3<
    \min\{\delta/10^7,\varepsilon_2/10^7\},
    \qquad\delta_1=\varepsilon_3.
\]
All implied constants may depend on
$a,b,\varepsilon_1,\varepsilon_2$ and $\varepsilon_3$.

For $x\in\mathbb{R}$ put
\[
    \varphi_x(y)
    =\frac{\phi(x+iy)}
    {\rho_\phi(1)e^{-\pi t_\phi/2}\sqrt{y}}
    =\sum_{n\neq 0}\lambda_\phi(|n|)e(nx)
    e^{\pi t_\phi/2}K_{it_\phi}(2\pi|n|y).
\]
Since $\rho_\phi(1)$ is real and nonzero,
$\varphi_x$ and $y\mapsto\phi(x+iy)$ have the same
sign changes. Put
\begin{align*}
    J(x)&=J_1(x,\delta)+t_\phi^\delta J_2(x,\delta),\\
    L_x(s)&=\sum_{1\leq n\leq t_\phi}
    \frac{\lambda_\phi(n)e(nx)}{n^s},\\
    J_1(x,\delta)&=
    \frac{\log t_\phi}{\sqrt{t_\phi}}
    \int_{t_\phi^{1-\delta}}^{t_\phi+7\log t_\phi}
    \left|L_x\left(\frac12+it\right)\right|^2
    \frac{dt}{(|t_\phi-t|+1)^{1/2}},\\
    J_2(x,\delta)&=
    \frac{\log t_\phi}{t_\phi}
    \int_0^{t_\phi^{1-\delta}}
    \left|L_x\left(\frac12+it\right)\right|^2dt
\end{align*}
as in \cite[Lemma 4.1]{Ki_2026}.
By \cite[Lemma 4.1]{Ki_2026}, we have
\[
    \int_{-1/2}^{1/2}J(x)\,dx
    \ll t_\phi^{\delta_1}.
\]

Put
\[
    F(x)=\int_a^b\varphi_x(y)^2\,dy.
\]

Let $M>0$. $\mathcal{T}_M$ denotes the set of all
$h_k$'s such that
\[
    t_\phi^{\varepsilon_2}
    +\int_a^b\varphi_x(y)^4\,dy+J(x)
    \geq M\frac{F(x)^2}{1+F(x)}
\]
for all $x\in h_k$.
By the $L^4$-norm bound of Ki \cite{Ki_2026},
\cite[(2.1)]{Ki_2026} and \cite[Lemma 4.1]{Ki_2026},
we have
\begin{align*}
    &M\sum_{\mathbf{h}_k\in\mathcal{T}_M}
    \int_{h_k}
    \frac{F(x)^2}{1+F(x)}\,dx\\
    &\qquad\leq t_\phi^{\varepsilon_2}
    +\sum_{h_k\in\mathcal{T}_M}
    \int_{\mathbf{h}_k}
    \left(\int_a^b\varphi_x(y)^4\,dy+J(x)\right)dx\\
    &\qquad\ll t_\phi^{\varepsilon_2}.
\end{align*}

On the other hand, by Theorem~\ref{thm:main} and
\cite[(2.1)]{Ki_2026}, we obtain
\[
    \int_{h_k}F(x)\,dx
    \gg t_\phi^{-\varepsilon_2/2}|h_k|.
\]
Hence, by the Cauchy--Schwarz inequality,
\begin{align*}
    \int_{h_k}
    \frac{F(x)^2}{1+F(x)}\,dx
    &\geq
    \frac{\left(\displaystyle\int_{h_k}
    F(x)\,dx\right)^2}
    {|h_k|+
    \displaystyle\int_{h_k}F(x)\,dx}\\
    &\gg t_\phi^{-\varepsilon_2}|h_k|,
\end{align*}
where the last inequality follows from the fact that
$u^2/(1+u)$ is increasing for $u\geq0$.
This replaces the claim in the proof of
\cite[Lemma 4.3(2)]{Ki_2026}.

By this, we have
\[
    Mt_\phi^{-\varepsilon_2}|\mathcal{T}_M|
    \frac{1}{t_\phi^{1-\varepsilon}}
    \ll t_\phi^{\varepsilon_2},
\]
or
\[
    |\mathcal{T}_M|
    \ll\frac{t_\phi^{1-\varepsilon+2\varepsilon_2}}{M}.
\]

We choose $M=t_\phi^{\varepsilon_1}$.
Then, for $h_k\notin\mathcal{T}_M$,
there exists $X_k\in h_k$ such that
\[
    t_\phi^{\varepsilon_2}
    +\int_a^b\varphi_{X_k}(y)^4\,dy+J(X_k)
    \leq t_\phi^{\varepsilon_1}
    \frac{F(X_k)^2}{1+F(X_k)}.
\]
Since
\[
    \frac{F(X_k)^2}{1+F(X_k)}
    \leq\min\{F(X_k)^2,F(X_k)\},
\]
we have
\[
    t_\phi^{\varepsilon_2}
    +\int_a^b\varphi_{X_k}(y)^4\,dy
    \leq t_\phi^{\varepsilon_1}F(X_k)^2
\]
and
\[
    J(X_k)\leq t_\phi^{\varepsilon_1}F(X_k).
\]

By this and the H\"older inequality
\[
    \int_a^b\varphi_{X_k}(y)^2\,dy
    \leq
    \left[\int_a^b|\varphi_{X_k}(y)|\,dy\right]^{2/3}
    \left[\int_a^b\varphi_{X_k}(y)^4\,dy\right]^{1/3},
\]
we obtain
\[
    t_\phi^{-(\varepsilon_1-\varepsilon_2)/2}
    \ll\int_a^b\varphi_{X_k}(y)^2\,dy
    \ll t_\phi^{\varepsilon_1}
    \left[\int_a^b|\varphi_{X_k}(y)|\,dy\right]^2
\]
and
\[
    J_1(X_k,\delta)+t_\phi^\delta J_2(X_k,\delta)
    \leq t_\phi^{\varepsilon_1}
    \int_a^b\varphi_{X_k}(y)^2\,dy.
\]

For those $X_k$'s and
$\beta_k=\{X_k+iy:a\leq y<b\}$,
we follow the proof of \cite[Lemma 4.4(2)]{Ki_2026}.
Put
\[
    \mathcal{M}_\lambda(\varphi_{X_k})
    =\left(\frac{1}{b-a}\int_a^b
    |\varphi_{X_k}(y)|^\lambda\,dy
    \right)^{1/\lambda}
    \qquad(\lambda=1,2).
\]
Then, we have
\[
    \mathcal{M}_1(\varphi_{X_k})
    \gg t_\phi^{-\varepsilon_1/2}M_2(\varphi_{X_k}),
    \qquad
    \mathcal{M}_2(\varphi_{X_k})
    \gg t_\phi^{-(\varepsilon_1-\varepsilon_2)/4}.
\]

Taking
\[
    \eta=\frac{t_\phi^{8\varepsilon_1}(b-a)}{t_\phi},
\]
by \cite[Lemma 4.1]{Ki_2026}, we have
\begin{align*}
    J(\varphi_{X_k},\eta)
    &:=\frac{1}{b-a}\int_a^b
    \left|\int_0^\eta
    \varphi_{X_k}(y+\theta)\,d\theta\right|dy\\
    &\ll\frac{1}{t_\phi}
    +\frac{\sqrt{J_1(X_k,\delta)}}{t_\phi^{1-\delta}}
    +\eta\sqrt{J_2(X_k,\delta)}\\
    &\ll\frac{1}{t_\phi}
    +\left(
    \frac{t_\phi^{\varepsilon_1/2}}{t_\phi^{1-\delta}}
    +\eta t_\phi^{-\delta/2+\varepsilon_1/2}
    \right)M_2(\varphi_{X_k})\\
    &\ll\frac{1}{t_\phi}
    +\left(t_\phi^{-1+11\varepsilon_1/2}
    +\eta t_\phi^{-2\varepsilon_1}\right)
    \mathcal{M}_2(\varphi_{X_k})\\
    &=o\left(
    \left(t_\phi^{-\varepsilon_1/2}\right)^3
    \mathcal{M}_2(\varphi_{X_k})\eta
    \right).
\end{align*}

Here \cite[Lemma 4.1]{Ki_2026} is stated for
$a>0$ and $h=b-a>1$.
If $b-a\leq1$, we apply it to the interval
$[a,b+1]$ and use the nonnegativity of the
outer integrand.
Note also that $\varphi_{X_k}$ is continuous
on $[a,b+\eta]$.

Thus, applying Littlewood's theorem as in the
proof of \cite[Lemma 4.4(2)]{Ki_2026}, we obtain
\[
    K^{\beta_k}(\phi)
    \gg t_\phi^{1-9\varepsilon_1}.
\]

Finally, replacing $\varepsilon_1$ by $\varepsilon_1/9$
in the above argument and choosing
$0<\varepsilon_2<\varepsilon_1/(9\cdot10^7)$, we have
\[
    \frac{\varepsilon_1}{9}-2\varepsilon_2
    >\frac{\varepsilon_1}{10}.
\]
Therefore, Corollary 2 follows. \qed

\bibliographystyle{amsalpha}
\bibliography{ref}

@article{Soundararajan2010,
  author  = {Soundararajan, K.},
  title   = {Quantum unique ergodicity for {$\mathrm{SL}_2(\mathbb{Z})\backslash\mathbb{H}$}},
  journal = {Ann. of Math. (2)},
  volume  = {172},
  number  = {2},
  year    = {2010},
  pages   = {1529--1538},
  doi     = {10.4007/annals.2010.172.1529}
}

@article{Lindenstrauss2006,
  author  = {Lindenstrauss, E.},
  title   = {Invariant measures and arithmetic quantum unique ergodicity},
  journal = {Ann. of Math. (2)},
  volume  = {163},
  number  = {1},
  year    = {2006},
  pages   = {165--219},
  doi     = {10.4007/annals.2006.163.165}
}

@article{Balogh1967,
  author  = {Balogh, C. B.},
  title   = {Asymptotic expansions of the modified {B}essel function of the third kind of imaginary order},
  journal = {SIAM J. Appl. Math.},
  volume  = {15},
  number  = {5},
  year    = {1967},
  pages   = {1315--1323},
  doi     = {10.1137/0115114}
}

@misc{DLMF,
  key          = {{\relax DLMF}},
  title        = {{NIST} {D}igital {L}ibrary of {M}athematical {F}unctions},
  howpublished = {\url{https://dlmf.nist.gov/}, Release 1.2.9 of 2026-12-15},
  note         = {F.~W.~J. Olver, A.~B. {Olde Daalhuis}, D.~W. Lozier, B.~I. Schneider, R.~F. Boisvert, C.~W. Clark, B.~R. Miller, B.~V. Saunders, H.~S. Cohl, and M.~A. McClain, eds.}
}

@article{Dunster2026,
  author  = {Dunster, T. M.},
  title   = {Uniform asymptotic expansions for {B}essel functions of imaginary order and their zeros},
  journal = {Integral Transforms Spec. Funct.},
  volume  = {37},
  number  = {7},
  year    = {2026},
  pages   = {497--528},
  doi     = {10.1080/10652469.2025.2524721}
}

@article{Ghosh2013,
  author  = {Ghosh, A. and Reznikov, A. and Sarnak, P.},
  title   = {Nodal domains of {M}aass forms {I}},
  journal = {Geom. Funct. Anal.},
  volume  = {23},
  number  = {5},
  year    = {2013},
  pages   = {1515--1568},
  doi     = {10.1007/s00039-013-0237-4}
}

@article{IwaniecSarnak1995,
  author  = {Iwaniec, H. and Sarnak, P.},
  title   = {{$L^\infty$} norms of eigenfunctions of arithmetic surfaces},
  journal = {Ann. of Math. (2)},
  volume  = {141},
  number  = {2},
  year    = {1995},
  pages   = {301--320}
}

@article{Ki_2026,
  author  = {Ki, H.},
  title   = {{$L^4$}-norms and sign changes of {M}aass forms},
  journal = {Ann. of Math. (2)},
  volume  = {204},
  number  = {2},
  year    = {2026},
  pages   = {741--775},
  doi     = {10.4007/annals.2026.204.2.5}
}

@book{Olver1997,
  author    = {Olver, F. W. J.},
  title     = {Asymptotics and special functions},
  series    = {AKP Classics},
  publisher = {A K Peters, Ltd.},
  address   = {Wellesley, MA},
  year      = {1997},
  note      = {Reprint of the 1974 original, Academic Press, New York}
}

@unpublished{zenz2026,
  author = {Zenz, P.},
  title  = {Quantitative nodal domain count for {M}aass forms},
  note   = {Preprint, arXiv:2610.31857},
  year   = {2026}
}

\end{document}